\documentclass[a4paper]{amsart}
\usepackage{amsmath,amssymb,amsfonts,mathrsfs}
\usepackage[T1]{fontenc}

\ifdefined\XeTeXrevision
  \DeclareFontFamily{T1}{ecroman}{}
  \newcommand*{\DeclareECShape}[3]{%
    \DeclareFontShape{T1}{ecroman}{#1}{#2}%
      {<5><6><7><8><9><10><10.95><12><14.4><17.28><20.74><24.88><29.86><35.83>genb*#3}{}}
  \DeclareECShape{m}{n}{ecrm}
  \DeclareECShape{m}{sc}{eccc}
  \DeclareECShape{m}{it}{ecti}
  \DeclareECShape{m}{sl}{ecsl}
  \DeclareECShape{bx}{n}{ecbx}
  \DeclareECShape{bx}{it}{ecbi}
  \DeclareFontShape{T1}{ecroman}{b}{n}{<->ssub * ecroman/bx/n}{}

\fi
\usepackage[english]{babel}
\usepackage{array,enumitem}
\usepackage{needspace}
\usepackage{xurl}
\usepackage[hidelinks,bookmarksnumbered]{hyperref}
\usepackage{bookmark}

\theoremstyle{plain}
\newtheorem{theorem}{Theorem}[section]
\newtheorem{proposition}[theorem]{Proposition}
\newtheorem{lemma}[theorem]{Lemma}
\newtheorem{corollary}[theorem]{Corollary}
\newtheorem{definition}[theorem]{Definition}
\newtheorem*{existencetheorem}{Theorem}
\newtheorem{maintheorem}{Theorem}

\theoremstyle{remark}

\numberwithin{equation}{section}

\allowdisplaybreaks[1]

\DeclareMathOperator{\Gal}{Gal}
\DeclareMathOperator{\ord}{ord}
\DeclareMathOperator{\Spec}{Spec}
\DeclareMathOperator{\Frac}{Frac}
\DeclareMathOperator{\Ram}{Ram}
\DeclareMathOperator{\im}{im}
\newcommand{\Q}{\mathbb Q}
\newcommand{\Z}{\mathbb Z}
\newcommand{\N}{\mathbb N}
\newcommand{\OO}{\mathcal O}
\newcommand{\Cp}{\mathbb C_p}
\newcommand{\et}{\mathrm{\acute{e}t}}
\newcommand{\etale}{\'{e}tale}

\newcommand{\LL}{\widetilde L}

\title[An analogue of Kida's formula for 
even \(K\)-groups]{An analogue of Kida's formula for 
even \(K\)-groups}
\hypersetup{
  pdftitle={An analogue of Kida's formula for 
even \(K\)-groups},
  pdfsubject={}
}

\author[Litong Deng]{Litong Deng}
\address{\textit{Litong Deng}, Qiuzhen College, Tsinghua University, 100084, Beijing, China}
\email{\it dlt23@mails.tsinghua.edu.cn}

\author[Haobo Qiu]{Haobo Qiu}
\address{\textit{Haobo Qiu}, Qiuzhen College, Tsinghua University, 100084, Beijing, China}
\email{\it qiuhb24@mails.tsinghua.edu.cn}

\author[Jinyuan Zhang]{Jinyuan Zhang}
\address{\textit{Jinyuan Zhang}, Qiuzhen College, Tsinghua University, 100084, Beijing, China}
\email{\it jinyuan-24@mails.tsinghua.edu.cn}

\begin{document}

\begin{abstract}
Let $p$ be an odd prime and let $m\ge 2$ be an even integer. For a number
field $K$, let $K_{\mathrm{cyc}}/K$ denote the cyclotomic
$\mathbb{Z}_p$-extension of $K$, and let $\mathcal{O}_{K_{\mathrm{cyc}}}$ be
its ring of integers. For each integer $n\ge 0$, let $K_n$ be the unique
intermediate field of $K_{\mathrm{cyc}}/K$ with $[K_n:K]=p^n$, and let
$\mathcal{O}_{K_n}$ be its ring of integers.  Let
$K_{2m-2}\mathcal{O}_{K_n}(p)$ denote the $p$-primary part of
$K_{2m-2}(\mathcal{O}_{K_n})$. In this paper we give an analytic proof of a
Kida-type formula for the Iwasawa invariants of
$K_{2m-2}\mathcal{O}_{K_n}(p)$ for cyclic extensions of totally real number
fields of degree $p$. As an application, for $p=3$ we exhibit a nonabelian
Galois extension $K/\mathbb{Q}$ and determine explicitly the structure of
$K_{2m-2}\mathcal{O}_{K_n}(3)$ for each $n$; this implies that
$
  K_{2m-2}\bigl(\mathcal{O}_{K_{\mathrm{cyc}}}\bigr)(3)
  \cong \mathbb{Q}_3/\mathbb{Z}_3 .
$
\end{abstract}
\maketitle

\section{Introduction}
\label{sec:intro}
\renewcommand{\theequation}{I.\arabic{equation}}

Let \(p\) be an odd prime. For a number field \(K\), let
\(K_{cyc}\) be the cyclotomic \(\Z_p\)-extension over $K$ and let \(K_n\) 
be the $n$-th layer with \([K_n:K]=p^n\).  Let $\mathcal{O}_K$ denote the ring of integers in $K$.
Denote by \(K_{2m-2}\OO_K\) the Quillen's algebraic $K$-groups, where \(m\ge 2\) is an integer,
and denote by \(K_{2m-2}\OO_K(p)\) the \(p\)-primary subgroup of $K_{2m-2}\mathcal{O}_K$. It is well known that $K_{2m-2}\mathcal{O}_K$ is finite. Let us denote $|K_{2m-2}\OO_{K_n}(p)|$ for the order of $K_{2m-2}\mathcal{O}_K(p)$.

\begin{existencetheorem}[Coates {\cite{Coates}}, Qin and Ji {\cite{JQ}}]
Keep the notation as above. There exist integers \(\mu_m(K)\), \(\lambda_m(K)\),
and \(\nu_m(K)\), depending only on \(K\), \(m\), and \(p\), such that
\begin{equation}\label{eq:arithmetic-growth}
\ord_p(|K_{2m-2}\OO_{K_n}(p)|)
 =\mu_m(K)\cdot p^n+\lambda_m(K)\cdot n+\nu_m(K)
\end{equation}
for all sufficiently large \(n\).
\end{existencetheorem}

Here $\ord$ is the additive valuation such that \(\ord_p(p)=1\).
The numbers \(\mu_m(K)\) and \(\lambda_m(K)\) are called the \(m\)-th arithmetic Iwasawa invariants.

\medskip

Sinnott's analytic proof of Kida's formula relates the Iwasawa invariants
of relative class numbers to \(p\)-adic \(L\)-functions
\cite[\S\S2--4]{Sin}. Han extends the analytic extension formula to
arbitrary totally odd characters of order prime to \(p\)
\cite[Theorem~2(1)]{Han}. The purpose of this paper is to derive the
corresponding formula for \(K\)-groups
by combining Han's theorem with the Quillen--Lichtenbaum formula. 

For a totally real field \(K\), put
\[
d_K=[K(\mu_p):K],\qquad
\delta_m(K)=
\begin{cases}
1,& d_K\mid m,\\
0,& d_K\nmid m.
\end{cases}
\]
Here, \(\mu_p\) denotes the group of \(p\)-th roots of unity.
For a cyclic extension \(E/F\) of degree \(p\), let \(R(E/F)\) be the
set of finite places of \(F\) that ramify in \(E\) and do not divide
\(p\). For \(v\nmid p\), let \(g_F(v)\) be the number of places of
\(F_{cyc}\) above \(v\), and set
\[
s(E/F)=\sum_{v\in R(E/F)}g_F(v).
\]
The finiteness of \(g_F(v)\), and an explicit expression for it, are
recalled in Lemma~\ref{lem:splitting}.

\medskip

The case for \(p=2\) and \(F=\mathbb{Q}\) is considered in \cite{DengLi}. In this paper, we generalize their results to odd prime \(p\) as the following theorem. 

\begin{maintheorem}\label{thm:main}
Let \(p>2\) be a prime and \(m\geq2\) be an even integer. Let \(F\) be a totally real
number field. Suppose that \(E/F\) is Galois of degree \(p\), that
\(E\cap F_{cyc}=F\), and that \(\mu_m(F)=0\). Then \(\mu_m(E)=0\), and
\begin{equation}\label{eq:main}
\lambda_m(E)
 =p\lambda_m(F)+(p-1)\bigl(s(E/F)-\delta_m(F)\bigr).
\end{equation}
\end{maintheorem}

\medskip

\bigskip

\smallskip
\noindent\textbf{Outline of the proof.}
For a totally real number field \(K\), denote by $\zeta_K(s)$ the Dedekind zeta function of $K$. By the Quillen-Lichtenbaum formula proved by Wiles, the proof of Theorem \ref{thm:main} reduce to comparing the $p$-adic valuations between 
$\zeta_{F_n}(1-m)$ and $\zeta_{E_n}(1-m)$ for $n$ sufficiently large. The method for this comparison is via the Deligne-Ribet $p$-adic $L$-function
and Sinnott's analytic Kida formula \cite{Sin} (refined by Han \cite{Han}). 

\medskip

Let \(S\) be a finite
set of finite places of $K$ containing \(S_p(K)=\{v:v\mid p\}\). Write
\(G_K=\Gal(\overline\Q/K)\) and
\(G_{K,S}=\Gal(K_S^{\mathrm{ab}}/K)\), where \(K_S^{\mathrm{ab}}\)
is the maximal abelian extension unramified outside \(S\) and infinity.
For \(v\notin S\), let \(\sigma_v\in G_{K,S}\) be arithmetic
Frobenius, with residue action \(x\mapsto x^{\N v}\). Here \(k(v)\) denotes the residue field of \(K_v\) and \(\N v=|k(v)|\). For a finite-order character \(\chi\) of \(G_{K,S}\), we define the imprimitive Artin \(L\)-function
\[
L^{(S)}_{K}(\chi,s)
 =\prod_{v\notin S}\bigl(1-\chi(\sigma_v)(\N v)^{-s}\bigr)^{-1},
 \qquad \operatorname{Re}(s)>1,
\]
and its meromorphic continuation. 

Since the Euler
factors at \(p\) are $p$-adic units at \(1-m\), from the identity
\[\zeta^{(S_p(K_n))}_{K_n}(1-m)=\prod_{\chi}L^{(S_p(K))}_K(\chi,1-m),\]
we reduce to studying the behavior of the $p$-adic valuations of $L^{(S_p(K))}_{K}(\chi,1-m)$ under cyclic $p$-extensions for every character $\chi$ of ${\rm Gal}(K_n/K)$.

\medskip

Let \(\N_K\) denote the cyclotomic character over $K$
and let \(\omega:\Z_p^{\times}\to\mu_{p-1}\) denote the Teichm\"uller character. Define $\theta_K=\omega\circ \N_K$. Note that $d_K$ is the order of the image of $\theta_K$. Fix a topological generator $\gamma_K$ of ${\rm Gal}(K_{cyc}/K)$ and set $u_K=\N_K(\gamma_K)$. For each character $\chi$ of ${\rm Gal}(K_n/K)$, we denote by $\mathbb{Z}_p(\chi)$ the ring generated by the values of $\chi$ over $\mathbb{Z}_p$.  For each $j\in [0,d_K-1]\cap\mathbb{Z}$, 
Deligne and Ribet shows that,  there exists an element $\LL_{K,S_p(K)}(\theta^j_K,T)$ in the fraction field of 
$\mathbb{Z}_p(\chi)[[T]]$, such that, for each positive integer $m\equiv j\mod d_K$, we have
\[L^{S_p(K)}_K(\chi,1-m)=\LL_{K,S_p(K)}(\theta^j_K,\chi^{-1}(\gamma_K)u^{1-m}_K-1).\] 

\medskip

By extending Sinnott's analytic Kida formula, Han proves a theorem on the change of Iwasawa invariants for $\LL_{K,S}(\theta^j_K,T)$ under cyclic $p$-extensions. By using Han's variation, we deduce the variation of $p$-adic valuation of the product
\[\prod_{\chi}\LL_{K,S_p(K)}(\theta^m_K,\chi^{-1}(\gamma_K)u^{1-m}_K-1)\]
under cyclic $p$-extensions. 

Then the Quillen-Lichtenbaum formula gives the comparison \eqref{eq:comparison} of arithmetic and
analytic invariants. Converting back to the arithmetic
invariants we get the desired formula \eqref{eq:main}, and the Theorem \ref{thm:main} follows.

\bigskip

\smallskip
Next, we give the following two examples to illustrate this formula.

\smallskip
\noindent\textbf{Two cyclic quintic fields.}
Take \(p=5\) and \(m=2\). For \(q=11,101\), let \(E_q\) be the
unique degree-five subfield of \(\Q(\zeta_q)\). In
\(E_{11}/\Q\) and \(E_{101}/\Q\) the ramified primes contribute
\(s(E_{11}/\Q)=1\) and \(s(E_{101}/\Q)=5\), respectively.
In Proposition~\ref{prop:examples-quintic-initial}  we show that
\[
 K_2\OO_{E_{11}}(5)\simeq K_2\OO_{E_{101}}(5)\simeq\Z/5\Z.
\]
In this case, both \(\mu_2\)-invariants vanish. Since \(\lambda_2(\Q)=0\) and
\(\delta_2(\Q)=0\), the two tame contributions in Theorem~\ref{thm:main}
give
\(\lambda_2(E_{11})=4\) and \(\lambda_2(E_{101})=20\).

\smallskip
\noindent\textbf{A quadratic tower and a sextic tower.}
Take \(p=3\). Put \(F=\Q(\sqrt6)\) and let \(E\) be the splitting
field of \(Y^3-27Y+18\) over \(\Q\). Then \(E/F\) is cyclic of
degree three, with \(s(E/F)=0\) and \(\delta_m(F)=1\) for every
even \(m\geq2\). Here, note that $E/\mathbb{Q}$ is nonabelian.
Theorem~\ref{thm:examples-exact-towers}
determines the groups for every such \(m\) and every \(n\geq0\),
\[
 K_{2m-2}\OO_{F_n}(3)\simeq K_{2m-2}\OO_{E_n}(3)
   \simeq\Z/3^{\,n+1+\ord_3(m-1)}\Z.
\]
Thus \(\mu_m(F)=\mu_m(E)=0\) and \(\lambda_m(F)=\lambda_m(E)=1\).

\medskip

In the final part of the introduction, we give the layout of the paper.
Section~\ref{sec:analytic} establishes the growth of zeta values by
Artin factorization and a coefficient argument.
Section~\ref{sec:comparison} identifies \(\mu_m(K)\) and
\(\lambda_m(K)\) with analytic invariants, using classical theorems by
Quillen--Lichtenbaum and Wiles. Section~\ref{sec:han} applies Han's theorem and evaluates its local
sum. Section~\ref{sec:examples} computes the two examples using obtained results.

\medskip

\noindent\textbf{Declaration on AI use.} We used GPT-6 to assist with language editing, Latex typesetting, and numerical computation. AI assistance for mathematics was used for the data in Proposition \ref{prop:examples-quintic-initial} and Theorem \ref{thm:examples-exact-towers}, especially the exact values of certain zeta functions. We take full responsibility for the final text and the mathematical argument.

\bigskip

\section{\texorpdfstring{\(L\)-functions and Iwasawa invariants}{L-functions and Iwasawa invariants}}
\label{sec:analytic}
\renewcommand{\theequation}{\thesection.\arabic{equation}}

\subsection{Notation and \(p\)-adic \(L\)-functions}
\label{subsec:lfunctions}

Let \(p\) be an odd prime. Fix the algebraic closure
\(\overline\Q\subset\mathbb C\) of \(\Q\) in \(\mathbb C\) and
an embedding \(\iota_p:\overline\Q\hookrightarrow\overline\Q_p\). The valuation \(\ord_p\)
on \(\overline\Q_p\) is normalized by \(\ord_p(p)=1\). Let \(\Cp\) be the completion of
\(\overline\Q_p\).

Let \(K\subset\overline\Q\) be a totally real number field. We keep the notation in the introduction. For any \(a\in \mathbb{Z}_p^\times\), we may decompose it as \(a=\omega(a) \langle a \rangle\). So we can write
\begin{equation}\label{eq:cyclotomic-parts}
\theta_K=\omega\circ\N_K,\qquad
\kappa_K=\langle\N_K\rangle, \qquad
\N_K=\theta_K\kappa_K. 
\end{equation}
These characters factor through \(G_{K,S}\), and
\(\N_K(\sigma_v)=\N v\). The character \(\theta_K\) has order
\(d_K\), whereas \(\kappa_K\) identifies
\(\Gamma_K=\Gal(K_{cyc}/K)\) with an open subgroup of
\(1+p\Z_p\). Choose a topological generator \(\gamma_K\) of
\(\Gamma_K\), and put
\begin{equation}\label{eq:coordinates}
u_K=\N_K(\gamma_K)=\kappa_K(\gamma_K),\qquad
a_K=\ord_p(u_K-1),\qquad
g|_{K_{cyc}}=\gamma_K^{t_K(g)},
\end{equation}
for every \(g\in G_{K,S}\). Thus \(t_K(g)\in\Z_p\) and \(\kappa_K(g)=u_K^{t_K(g)}\). 
A character is \emph{totally even}, respectively
\emph{totally odd}, if it has value \(1\), respectively \(-1\), at
the complex conjugation attached to every real place.

For a totally even character of finite-order \(\chi\) of \(G_{K,S}\), the
Deligne--Ribet \(p\)-adic \(L\)-function constructed in \cite{DR}, satisfies (see \cite[\S2, (2.1)]{Sin})
\begin{equation}\label{eq:interpolation}
L^*_{K,S}(\chi,1-r)
 =L^{(S)}_{K}(\chi\theta_K^{-r},1-r),\qquad r\geq1.
\end{equation}
The algebraic values on the right are viewed in \(\overline\Q_p\). The function \(L^*_{K,S}(\chi,s)\) is analytic on \(\Z_p\), apart from a possible
simple pole at \(s=1\) when \(\chi=1\).

More precisely, let \(\alpha_{K,S}\) be the zeta pseudomeasure of
\cite[\S2, (2.2)]{Sin}. Here a pseudomeasure on a profinite abelian group
\(G\) is an element \(\alpha\) of the total ring of fractions of \(\Z_p[[G]]\) such that
\((1-g)\alpha\in\Z_p[[G]]\) for every \(g\in G\). Its specialization here is
\begin{equation}\label{eq:pseudomeasure}
L^*_{K,S}(\chi,s)
 =\int_{G_{K,S}}\chi\kappa_K^{1-s}\,d\alpha_{K,S}.
\end{equation}
Integrals against a pseudomeasure are interpreted in a fraction field
by first multiplying by a suitable \(1-g\).

Following \cite[\S2, (2.3)]{Sin}, we put
\[
\phi_{K,T}(g)=u_K^{t_K(g)}(1+T)^{-t_K(g)},\quad \text{for all } g\in G_{K,S},
\]
\begin{equation}\label{eq:L-fraction}
\LL_{K,S}(\chi,T)
 =\int_{G_{K,S}}\chi\phi_{K,T}\,d\alpha_{K,S}
 \in\Frac\bigl(\mathbb{Z}_p(\chi)[[T]]\bigr).
\end{equation}
The fraction \eqref{eq:L-fraction} is
nonzero for totally even \(\chi\).

\begin{proposition}\label{prop:twisting}
For a totally even finite-order character \(\chi\) of \(G_{K,S}\),
\begin{equation}\label{eq:specialization}
L^*_{K,S}(\chi,s)=\LL_{K,S}(\chi,u_K^s-1).
\end{equation}
This is an identity of meromorphic functions. If \(\psi\) is a
finite-order character factoring through \(\Gamma_K\), then
\[
\LL_{K,S}(\chi\psi,T)
 =\LL_{K,S}\bigl(\chi,\psi(\gamma_K)^{-1}(1+T)-1\bigr),
\]
\end{proposition}

\begin{proof}
These are the identities following \cite[\S 2]{Sin}. 
\end{proof}

\begin{lemma}\label{lem:denominator}
Let \(\chi\) be totally even and of order prime to \(p\). If
\(\chi\ne1\), then \(\LL_{K,S}(\chi,T)\in\mathbb{Z}_p(\chi)[[T]]\).
For the trivial character,
\[
(1+T-u_K)\LL_{K,S}(1,T)\in\Z_p[[T]].
\]
In particular, for the even integer \(m\geq2\),
\begin{equation}\label{eq:integral-numerator}
0\ne(1+T-u_K)^{\delta_m(K)}\LL_{K,S_p(K)}(\theta_K^m,T)
 \in\Z_p[[T]].
\end{equation}
\end{lemma}

\begin{proof}
Evaluate \((1-g)\alpha_{K,S}\) using \eqref{eq:L-fraction} we get
\[
\bigl(1-\chi(g)\phi_{K,T}(g)\bigr)\LL_{K,S}(\chi,T)
 =\int_{G_{K,S}}\chi\phi_{K,T}\,d\bigl((1-g)\alpha_{K,S}\bigr)
 \in\mathbb{Z}_p(\chi)[[T]].
\]

For \(\chi\ne1\), choose \(g\in\ker\kappa_K=\Gal(K_S^{\mathrm{ab}}/K_{cyc})\)
with \(\chi(g)\ne1\). Otherwise \(\chi\) would factor through the
pro-\(p\) group \(\Gamma_K\), contrary to its prime-to-\(p\) order. Then
\[
t_K(g)=0,\qquad
\phi_{K,T}(g)=1.
\]
Since the reduction mod \(p\) is injective on roots of unity of order prime to \(p\), we have \(1-\chi(g)\in \mathbb{Z}_p(\chi)^\times\). Divide by \(1-\chi(g)\) for the first assertion.

For \(\chi=1\), a lift \(g\) of \(\gamma_K\) has \(t_K(g)=1\), giving
\[
\left(1-\frac{u_K}{1+T}\right)\LL_{K,S}(1,T)\in\Z_p[[T]]
\]
But \(1+T\) is a unit, we obtain
\[(1+T-u_K)\LL_{K,S}(1,T)\in\Z_p[[T]].\]

Note that \(\theta_K^m\) is totally even and \(\Z_p^\times\)-valued, it has order prime to \(p\) and
\[
\theta_K^m=1\quad\Longleftrightarrow\quad d_K\mid m
 \quad\Longleftrightarrow\quad\delta_m(K)=1.
\]
Moreover, the extra factor in \eqref{eq:integral-numerator} does not vanish since \(b\zeta-u_K=0\) would imply \(u_K^m
 \ \in\ \mu_{p^\infty}\). 
The two cases and the nonvanishing of \eqref{eq:L-fraction} give
\eqref{eq:integral-numerator}.
\end{proof}

\medskip

\subsection{Analytic Iwasawa invariants}
\label{subsec:invariants}

\begin{definition}\label{def:analytic-invariants}
Let \(\mathfrak o\) be the ring of integers of a finite extension
of \(\Q_p\). For nonzero \(h(T)=\sum_{j\geq0}a_jT^j\in\mathfrak o[[T]]\),
put
\[
\mu(h)=\min_j\ord_p(a_j),\qquad
\lambda(h)=\min\{j:\ord_p(a_j)=\mu(h)\}.
\]
For a nonzero fraction \(f=h_1/h_2\), set
\[
\mu(f)=\mu(h_1)-\mu(h_2),\qquad
\lambda(f)=\lambda(h_1)-\lambda(h_2).
\]
For totally even \(\chi\) (hence \(\LL_{K,S}(\chi,T)\ne 0\)), we define
\[
\begin{aligned}
\mu_{K,S}(\chi)&=\mu\bigl(\LL_{K,S}(\chi,T)\bigr), \qquad \lambda_{K,S}(\chi)&=\lambda\bigl(\LL_{K,S}(\chi,T)\bigr).
\end{aligned}
\]
When the subscript \(S\) is omitted, we take \(S\) to be
\[
S_{\min}(\chi)=S_p(K)\cup\Ram_f(\chi),
\]
where \(\Ram_f(\chi)\) is the set of finite places at which \(\chi\)
is ramified. 
\end{definition}

The definitions for fractions are well defined. It is easy to see that both invariants are additive on products. They are unchanged by
extension of the coefficient field. If that field has ramification
index \(e\), then \(\mu(h)\in e^{-1}\Z_{\geq0}\).

The analytic invariants used throughout the rest of the paper are
\[
\mu_K(\theta_K^m),\qquad \lambda_K(\theta_K^m).
\]
Here \(\theta_K^m\) is totally even and is unramified outside \(p\),
so \(S_{\min}(\theta_K^m)=S_p(K)\).

\medskip

\subsection{Special values along the cyclotomic tower}
\label{subsec:special-values}

Fix a totally real number field \(K\) and an even integer \(m\geq2\). Write
\(G_n=\Gal(K_n/K)\) and \(\widehat G_n\) its character group. Set in this subsection
\[
f(T)=\LL_K(\theta_K^m,T),\qquad b=u_K^{1-m}.
\]
Note that \(\LL_K(\theta_K^m,T)\in \Frac(\Z_p[[T]])\) is not necessarily integral. 

\begin{proposition}\label{prop:finite-product}
For every \(n\geq0\),
\begin{equation}\label{eq:Artin}
\zeta^{(S_p(K_n))}_{K_n}(s)
 =\prod_{\psi\in\widehat G_n}L^{(S_p(K))}_{K}(\psi,s).
\end{equation}
At the critical integer \(1-m\), this gives
\begin{equation}\label{eq:finite-product}
\zeta^{(S_p(K_n))}_{K_n}(1-m)
 =\prod_{\zeta^{p^n}=1} f(b\zeta-1),
\end{equation}
where every factor is defined and nonzero. Consequently,
\begin{equation}\label{eq:valuation-sum}
\ord_p(\zeta_{K_n}(1-m))
 =\sum_{\zeta^{p^n}=1}\ord_p(f(b\zeta-1)).
\end{equation}
\end{proposition}

\begin{proof}
\eqref{eq:Artin} is known as the Artin factorization. Apply \eqref{eq:interpolation} with \(\chi=\theta_K^m\psi\) and \(r=m\),
and by Proposition~\ref{prop:twisting},
\[
\begin{aligned}
L^{(S_p(K))}_{K}(\psi,1-m)
 =L^*_{K,S_p(K)}(\theta_K^m\psi,1-m)=f\bigl(\psi(\gamma_K)^{-1}b-1\bigr).
\end{aligned}
\]
Evaluation at the generator induces a bijection
\[
\widehat G_n\longrightarrow\{\zeta\mid \zeta^{p^n}=1\},
\qquad\psi\longmapsto\psi(\gamma_K)^{-1}.
\]
Thus \eqref{eq:Artin} at \(s=1-m\) gives \eqref{eq:finite-product}.
Because \(K_n\) is totally real and
\(m\geq2\) is even, \(\zeta_{K_n}(1-m)\ne0\). Also the Euler factors at \(p\) are \(p\)-adic units. As a result, every factor in \eqref{eq:finite-product} is nonzero.
\end{proof}

We next give a lemma to evaluate the sum \eqref{eq:valuation-sum}. 

\begin{lemma}\label{lem:coefficient}
Let \(\mathfrak o\) be the ring of integers of a finite extension of
\(\Q_p\) with ramification index \(e\), and let
\(0\ne h\in\mathfrak o[[T]]\). If there is \(t\in\Cp^{\times}\) such that
 \(r=\ord_p(t)>0\) and \(e\lambda(h)r<1\), then
\[
\ord_p(h(t))=\mu(h)+\lambda(h)r.
\]
\end{lemma}

\begin{proof}
Write \(h=\sum_{j\geq0}a_jT^j\) and \(\ell=\lambda(h)\). By Definition~\ref{def:analytic-invariants}, \(\ord_p(a_\ell)=\mu(h)\) so that
\[\ord_p(a_\ell t^\ell)=\mu(h)+\ell r\]
For \(0\le j< \ell\), Definition~\ref{def:analytic-invariants} gives \(\ord_p(a_j)>\mu(h)\) and hence
\[\ord_p(a_jt^j)\ge \mu(h)+e^{-1}+jr\]
Note that \((r-j)e\ell\le re\ell<1\), the right hand side is strictly larger than \(\mu(h)+\ell r\). For \(j> \ell\), 
\[\ord_p(a_jt^j)\geq\mu(h)+jr>\mu(h)+\ell r\]
\end{proof}

\begin{lemma}\label{lem:sampling}
Let \(\mathfrak o\) be the ring of integers of a finite extension of
\(\Q_p\). Let \(0\ne g\in\mathfrak o[[T]]\) and \(b\in1+p\Z_p\).
Assume that \(g(b\zeta-1)\ne0\) for every root of unity \(\zeta\)
of \(p\)-power order. Then there is a constant \(C_g\) such that, for all sufficiently
large \(n\),
\[
\sum_{\zeta^{p^n}=1}\ord_p(g(b\zeta-1))
 =\mu(g)\cdot p^n+\lambda(g)\cdot n+C_g.
\]
\end{lemma}

\begin{proof}
For \(j\geq1\), let \(\zeta\) have order \(p^j\), and put
\[
r_j=\ord_p(\zeta-1)=\frac{1}{p^{j-1}(p-1)}.
\]
Let \(e\) be the ramification index of the fraction field of \(\mathfrak o\).
Since \(r_j\) decreases to zero, we can choose a large integer \(j_0\geq1\) with
\[
r_{j_0}<\ord_p(b-1),\qquad e\lambda(g)r_{j_0}<1. 
\]
For \(j>j_0\), the two terms in
\(b\zeta-1=(b-1)\zeta+(\zeta-1)\) have distinct valuations by the first condition. Thus \(\ord_p(b\zeta-1)=r_j\) and we can use Lemma~\ref{lem:coefficient} with \(t=b\zeta-1\) to get
\[
\begin{aligned}
\ord_p(g(b\zeta-1))&=\mu(g)+\lambda(g)r_j.
\end{aligned}
\]
Summing over all roots of unity of exact order \(p^j\) we get
\[\sum_{\operatorname{ord}(\xi)=p^j}\ord_p(g(b\xi-1))
 =p^{j-1}(p-1)\mu(g)+\lambda(g).\]
The remaining roots contribute the finite constant
\(C_0=\sum_{\xi^{p^{j_0}}=1}\ord_p(g(b\xi-1))\). Summing for \(n\geq j_0\) yields
\[
\begin{aligned}
\sum_{\zeta^{p^n}=1}\ord_p(g(b\zeta-1))
 &= C_0+\mu(g)(p^n-p^{j_0})+\lambda(g)(n-j_0).
\end{aligned}
\]
We can take
\[C_g=C_0-\mu(g)p^{j_0}-\lambda(g)j_0.\]
\end{proof}

\begin{theorem}\label{thm:zeta-growth}
Let \(K\) be totally real and let \(m\geq2\) be even. For all
sufficiently large \(n\),
\begin{equation}\label{eq:zeta-growth}
\ord_p(\zeta_{K_n}(1-m))
 =\mu_K(\theta_K^m)\cdot p^n+\lambda_K(\theta_K^m)\cdot n+C_{K,m},
\end{equation}
where \(C_{K,m}\) is independent of \(n\).
\end{theorem}

\begin{proof}
Take \(f(T)=\LL_K(\theta_K^m,T)\) and \(b=u_K^{1-m}\). Let \(h(T)=(1+T-u_K)^{\delta_m(K)}\), then Lemma~\ref{lem:denominator} gives a nonzero element
\[
g(T)=h(T)f(T)\in\Z_p[[T]].
\]
If \(\zeta\) has \(p\)-power order, the nonvanishing of \(b\zeta-u_K\) and Proposition~\ref{prop:finite-product} now give
\[
g(b\zeta-1)\ne0.
\]
By \eqref{eq:valuation-sum} and
Lemma~\ref{lem:sampling} applied to \(g\) and \(h\), for all
sufficiently large \(n\) we have
\[
\begin{aligned}
\ord_p(\zeta_{K_n}(1-m))=
 \bigl(\mu(g)-\mu(h)\bigr)\cdot p^n
   +\bigl(\lambda(g)-\lambda(h)\bigr)\cdot n+C_g-C_h.
\end{aligned}
\]
By Definition~\ref{def:analytic-invariants},
\[
\mu(g)-\mu(h)=\mu_K(\theta_K^m),\qquad
\lambda(g)-\lambda(h)=\lambda_K(\theta_K^m).
\]
This gives \eqref{eq:zeta-growth} with \(C_{K,m}=C_g-C_h\).
\end{proof}

\bigskip

\section{Comparison with even \texorpdfstring{\(K\)}{K}-groups}
\label{sec:comparison}

\subsection{The cohomological special value formula}
\label{subsec:cohomology}

For a number field \(K\), put \(X_K=\Spec\OO_K[1/p]\).
We write \(\Z_p(m)\) for the \(m\)-th Tate twist. We use the following two established theorems.

\begin{theorem}[{\cite[VI, Theorem~8.2]{Wei}}]\label{thm:QL}
For any number field \(K\), any odd prime \(p\), and any \(m\geq2\),
there is a natural isomorphism of finite groups
\begin{equation}\label{eq:QL}
K_{2m-2}\OO_K(p)
 \simeq H^2_{\et}(X_K,\Z_p(m)).
\end{equation}
\end{theorem}

\begin{theorem}[{\cite[VI, Theorem~8.7]{Wei}}]\label{thm:Wiles}
Let \(K\) be totally real, \(p>2\), and \(m\geq2\) even. Then
\(H^1_{\et}(X_K,\Z_p(m))\) and
\(H^2_{\et}(X_K,\Z_p(m))\) are finite, and
\begin{equation}\label{eq:Wiles}
\begin{aligned}
\ord_p(\zeta_K(1-m))
 &=\ord_p(|H^2_{\et}(X_K,\Z_p(m))|)-\ord_p(|H^1_{\et}(X_K,\Z_p(m))|).
\end{aligned}
\end{equation}
\end{theorem}

\medskip

\subsection{The degree-one term}
\label{subsec:H1}

\begin{proposition}\label{prop:H1-growth}
Let \(p>2\), \(K\) be totally real, \(m\geq2\) be even,
and \(X_n=\Spec\OO_{K_n}[1/p]\). For every \(n\geq0\),
the group \(H^1_{\et}(X_n,\Z_p(m))\) is finite cyclic and
\begin{equation}\label{eq:H1-growth}
\ord_p(|H^1_{\et}(X_n,\Z_p(m))|)
 =\delta_m(K)\bigl(n+a_K+\ord_p(m)\bigr).
\end{equation}
\end{proposition}

\begin{proof}
For a number field \(L\), put \(G_L=\Gal(\overline L/L)\) and
\(w_m^{(p)}(L)=|\mu_{(p)}(m)^{G_L}|\), as in
\cite[VI, Definition~2.1]{Wei}.
By \cite[VI, Exercise~8.3]{Wei}, 
\[
H^1_{\et}(X_n,\Z_p(m))
 \simeq \Z/w_m^{(p)}(K_n)\Z.
\]
As \(m\) is even and \(K_n\) is totally real, the free rank in this
formula is \(r_2(K_n)=0\), so the group is finite cyclic of order
\(w_m^{(p)}(K_n)\).

For any number field \(L\), put
\[
 A(L)=\max\{r\geq1\mid\mu_{p^r}\subset L(\mu_p)\}.
\]
Then \cite[VI, Proposition~2.2]{Wei} gives
\[
w_m^{(p)}(L)=
\begin{cases}
p^{A(L)+\ord_p(m)},&d_L\mid m,\\
1,&d_L\nmid m.
\end{cases}
\]

Put \(\Delta_K=\theta_K(G_K)\).
The cyclotomic character and \eqref{eq:cyclotomic-parts}
identify \(\Gal(K(\mu_{p^\infty})/K)\) with
\(\Delta_K\times(1+p^{a_K}\Z_p)\).
Through this identification one can compute the Galois groups
\begin{enumerate}
\item[\(\bullet\)] \(\Gal(K(\mu_{p^\infty})/K(\mu_{p^r}))
 =\{1\}\times(1+p^{\max(r,a_K)}\Z_p)\). 

\item[\(\bullet\)] \(\Gal(K(\mu_{p^\infty})/K(\mu_p))
 =\{1\}\times(1+p^{a_K}\Z_p)\). 

\item[\(\bullet\)] \(\Gal(K(\mu_{p^\infty})/K_n)=\Delta_K\times(1+p^{a_K+n}\Z_p)\). 

\item[\(\bullet\)] \(\Gal(K(\mu_{p^\infty})/K_n(\mu_p))=\{1\}\times(1+p^{a_K+n}\Z_p)\). 

\item[\(\bullet\)] \(\Gal(K_n(\mu_p)/K_n)\simeq\Delta_K\). 
\end{enumerate}

From the computation above and the equivalence
\[
\begin{aligned}
\mu_{p^r}\subset K_n(\mu_p)&\quad\Longleftrightarrow\quad r\leq a_K+n
\end{aligned}
\]
we obtain \(A(K_n)=a_K+n\) and \(d_{K_n}=d_K\). Substituting into the
order formula gives
\[
w_m^{(p)}(K_n)=p^{\,\delta_m(K)(a_K+n+\ord_p(m))},
\]
which proves \eqref{eq:H1-growth}.
\end{proof}

Combining \eqref{eq:QL}, \eqref{eq:Wiles}, and
\eqref{eq:H1-growth} gives the following exact finite layer identity:
\begin{equation}\label{eq:finite-arithmetic}
\begin{aligned}
\ord_p(|K_{2m-2}\OO_{K_n}(p)|)
 &=\ord_p(\zeta_{K_n}(1-m))+\delta_m(K)\bigl(n+a_K+\ord_p(m)\bigr).
\end{aligned}
\end{equation}
The essential comparison is consequently the growth formula obtained
by inserting Theorem~\ref{thm:zeta-growth} into this identity.

\medskip

\subsection{The arithmetic--analytic comparison}
\label{subsec:comparison-theorem}

\begin{theorem}\label{thm:comparison}
Let \(p>2\), let \(K\) be totally real, and let \(m\geq2\) be even.
For all sufficiently large \(n\),
\begin{equation}\label{eq:comparison-growth}
\begin{aligned}
\ord_p(|K_{2m-2}\OO_{K_n}(p)|)
 &=\mu_K(\theta_K^m)\cdot p^n+\bigl(\lambda_K(\theta_K^m)+\delta_m(K)\bigr)\cdot n+C,
\end{aligned}
\end{equation}
where \(C\) is independent of \(n\). In particular,
\begin{equation}\label{eq:comparison}
\mu_m(K)=\mu_K(\theta_K^m),\qquad
\lambda_m(K)=\lambda_K(\theta_K^m)+\delta_m(K).
\end{equation}
\end{theorem}

\begin{proof}
For all sufficiently large \(n\), substituting \eqref{eq:zeta-growth}
in \eqref{eq:finite-arithmetic} gives
\[
\begin{aligned}
\ord_p(|K_{2m-2}\OO_{K_n}(p)|)
 &=\mu_K(\theta_K^m)\cdot p^n
   +\bigl(\lambda_K(\theta_K^m)+\delta_m(K)\bigr)\cdot n\\
 &\quad+C_{K,m}+\delta_m(K)\bigl(a_K+\ord_p(m)\bigr).
\end{aligned}
\]
This is \eqref{eq:comparison-growth}. 

Put \(h(T)=1+T-u_K\). By Lemma~\ref{lem:denominator},
\[
P_m(T)=h(T)^{\delta_m(K)}\LL_K(\theta_K^m,T)
 \in\Z_p[[T]]\smallsetminus\{0\}.
\]
Note that \(\ord_p(1-u_K)>0\), we have 
\[
\qquad
\mu(h)=0,\qquad\lambda(h)=1.
\]
Additivity of the invariants therefore gives
\[
\begin{aligned}
\mu(P_m)&=\mu_K(\theta_K^m)=\mu_m(K),
\end{aligned}
\]
and
\[\lambda(P_m)=\lambda_K(\theta_K^m)+\delta_m(K)=\lambda_m(K).\]
\end{proof}

\bigskip

\section{Han's formula and the local correction}
\label{sec:han}

\subsection{Han's theorem}
\label{subsec:Han}

Let \(E/F\) be Galois of degree \(p\), with \(F\) totally real and
\(E\cap F_{cyc}=F\). Then \(E\) is totally real.
Moreover,
\begin{equation}\label{eq:tower-compatibility}
E_{cyc}=EF_{cyc},\qquad E_n=EF_n.
\end{equation}
Restriction identifies \(\Gamma_E\) with \(\Gamma_F\). We choose
corresponding generators, so \(u_E=u_F\).
Recall that \(R(E/F)\) is the
set of finite places of \(F\) that ramify in \(E\) and do not divide
\(p\). For every \(v\in R(E/F)\), there is a unique place \(w\) of \(E\) lying over \(v\) and \(e(w/v)=p,\ f(w/v)=1\).

\begin{theorem}[{\cite[Theorem~2(1)]{Han}}]\label{thm:Han}
Let \(E/F\) satisfy the preceding hypotheses. Let \(\chi\) be a
totally even finite-order character of \(G_F\) whose order is prime
to \(p\), and let \(\chi_E=\chi|_{G_E}\). If \(\mu_F(\chi)=0\),
then \(\mu_E(\chi_E)=0\) and
\begin{equation}\label{eq:Han}
\begin{aligned}
\lambda_E(\chi_E)
 &=[E_{cyc}:F_{cyc}]\lambda_F(\chi)+\sum_{\substack{w\in V_{E_{cyc},f},\ w\nmid p\\
       (\chi\theta_F^{-1})(w|_F)=1}}(e(w)-1).
\end{aligned}
\end{equation}
Here \(V_{E_{cyc},f}\) is the set of all finite places of \(E_{cyc}\), and \(e(w)\) is the ramification index of \(w\) in \(E_{cyc}/F_{cyc}\).
\end{theorem}

\medskip

\subsection{Evaluation of the local terms}
\label{subsec:local}

\begin{lemma}\label{lem:splitting}
For a finite place \(v\nmid p\) of \(F\), let \(\sigma_v\) be
arithmetic Frobenius in \(G_{F,S_p(F)}\), and put
\(t_F(v)=t_F(\sigma_v)\). Then \(t_F(v)\ne0\), and
\[
g_F(v)=p^{\ord_p(t_F(v))}.
\]
This shows the finiteness of \(g_F(v)\) and therefore the finiteness of \(s(E/F)\).
\end{lemma}

\begin{proof}
Put \(b=t_F(v)\) and \(\gamma_n=\gamma_F|_{F_n}\).
By \eqref{eq:cyclotomic-parts} and \eqref{eq:coordinates},
\[
 u_F^b=\kappa_F(\sigma_v)=\langle\N v\rangle.
\]
If \(b=0\), then \(\N v=\omega(\N v)\), so \((\N v)^{p-1}=1\).
This contradicts \(\N v>1\). Put \(r=\ord_p(b)\).
The tower is unramified at \(v\), so its decomposition group \(D_n(v)\)
in \(\Gal(F_n/F)\) is generated by arithmetic Frobenius
\[\operatorname{Frob}_v=\sigma_v|_{F_n}
                      =\gamma_n^{b\bmod p^n}.\]
Thus we get \( |D_n(v)|=p^{\max(n-r,0)}\)
and
\[
\begin{aligned}
 |\{v_n\in V_{F_n,f}: v_n|_F=v\}|
         &=\frac{p^n}{|D_n(v)|}=p^{\min(n,r)}.
\end{aligned}
\]
Here \(V_{F_n,f}\) denotes the finite places of \(F_n\). The restriction
maps on the sets of places above \(v\) are surjective. For \(n\geq r\)
both successive sets have \(p^r\) elements, so every such restriction
is bijective. Hence \(g_F(v)=p^r\).
\end{proof}

\begin{lemma}\label{lem:ramification-congruence}
For every \(v\in R(E/F)\),
\[
\N v\equiv1\pmod p,\qquad \theta_F(v)=1.
\]
\end{lemma}

\begin{proof}
For the unique place \(u\) above \(v\), the extension \(E_u/F_v\)
is totally ramified of degree \(p\) and they both have residue field \(k(v)\). Let \(G_i\) be the ramification groups of \(E_u/F_v\). If \(\ell\neq p\) is the characteristic of \(k(v)\), then \(G_1\) is an \(\ell\)-group. Since \(G_0\) has order \(p\), \(G_1\) is in fact trivial. There is an injection
\[G_0/G_1\to k(v)^\times\]
Hence \(p\) divides \(|k(v)^\times|=\N v-1\) and \(\theta_F(v)=\omega(\N v)=1\). 
\end{proof}

The next lemma is well known and we omit the proof. 

\begin{lemma}\label{lem:places-in-tower}
Let \(w\nmid p\) be any finite place of \(E_{cyc}\), and put
\(v=w|_F\) and \(v_\infty=w|_{F_{cyc}}\).
\begin{enumerate}[label=\textup{(\roman*)}]
\item If \(v\) is unramified in \(E/F\), then \(w\) is
unramified in \(E_{cyc}/F_{cyc}\), so \(e(w)=1\).
\item If \(v\) is ramified in \(E/F\), then \(w\) is the unique
place of \(E_{cyc}\) above \(v_\infty\), and \(e(w)=p\).
\end{enumerate}
Here \(e(w)\) is the ramification index of \(w\) in \(E_{cyc}/F_{cyc}\).
\end{lemma}

\begin{corollary}\label{cor:local-sum}
For \(\chi=\theta_F^m\), with \(m\geq2\) even, one has
\begin{equation}\label{eq:local-sum}
\sum_{\substack{w\in V_{E_{cyc},f},\ w\nmid p\\
       (\chi\theta_F^{-1})(w|_F)=1}}(e(w)-1)
 =(p-1)s(E/F).
\end{equation}
Only finitely many summands are nonzero.
\end{corollary}

\begin{proof}
Write \(v=w|_F\). By Lemma~\ref{lem:places-in-tower}\textup{\,(i)}, if \(v\notin R(E/F)\) then \(e(w)-1=0\). If \(v\in R(E/F)\), Lemma~\ref{lem:ramification-congruence} gives
\((\chi\theta_F^{-1})(v)=\theta_F^{m-1}(v)=1\). Each of the
\(g_F(v)\) places of \(F_{cyc}\) above \(v\) has a unique extension
\(w\) to \(E_{cyc}\) with \(e(w)=p\) by
Lemma~\ref{lem:places-in-tower}\textup{\,(ii)}. The sum in
\eqref{eq:local-sum} is therefore
\[
 \sum_{v\in R(E/F)}g_F(v)(p-1)=(p-1)s(E/F).
\]
Finiteness follows from Lemma~\ref{lem:splitting} and the finiteness of
\(R(E/F)\).
\end{proof}

\begin{proposition}\label{prop:analytic-extension}
If \(\mu_F(\theta_F^m)=0\), then \(\mu_E(\theta_E^m)=0\), and
\begin{equation}\label{eq:analytic-extension}
\lambda_E(\theta_E^m)
 =p\lambda_F(\theta_F^m)+(p-1)s(E/F).
\end{equation}
\end{proposition}

\begin{proof}
Set \(\chi=\theta_F^m\). 
Since \(m\) is even and \(\chi\) has order dividing \(p-1\), Theorem~\ref{thm:Han} applies to \(\chi\). It gives
\(\mu_E(\theta_E^m)=0\) and the formula \eqref{eq:Han}.
Linear disjointness and \eqref{eq:tower-compatibility} give
\[
 \deg(E_{cyc}/F_{cyc})=\deg(EF_{cyc}/F_{cyc})=\deg(E/F)=p.
\]
With \(\chi\theta_F^{-1}=\theta_F^{m-1}\), Corollary~\ref{cor:local-sum}
evaluates the local sum in \eqref{eq:Han} as \((p-1)s(E/F)\).
Substitution gives \eqref{eq:analytic-extension}.
\end{proof}

\medskip

\subsection{Proof of the main theorem}
\label{subsec:main-proof}

\begin{proof}[Proof of Theorem~\ref{thm:main}]
We have seen that \(E\) is also totally real.
The degree \(d_F\) divides \(p-1\), so \(E\cap F(\mu_p)=F\) and
\[
 \deg(E(\mu_p)/E)=\deg(F(\mu_p)/F).
\]
In particular
\[
 d_E=d_F,\qquad \delta_m(E)=\delta_m(F).
\]
Theorem~\ref{thm:comparison} and Proposition~\ref{prop:analytic-extension}
give the implication
\[
 0=\mu_m(F)=\mu_F(\theta_F^m)
 \quad\Longrightarrow\quad
 \mu_E(\theta_E^m)=\mu_m(E)=0.
\]
For the \(\lambda\)-invariants, the same two results give
\[
\begin{aligned}
 \lambda_m(E)-\delta_m(E)=p\bigl(\lambda_m(F)-\delta_m(F)\bigr)+(p-1)s(E/F).
\end{aligned}
\]
Adding \(\delta_m(E)=\delta_m(F)\) proves \eqref{eq:main}.
\end{proof}

\bigskip

\section{Examples and exact finite layer calculations}
\label{sec:examples}

We give two examples: two cyclic quintic fields with the same initial
\(5\)-primary group but different Iwasawa invariants, and an exact
calculation in a quadratic tower and a non-abelian sextic tower.
We use the notation of Sections~\ref{sec:analytic}--\ref{sec:han}.

Fix an odd prime \(p\). For a totally real field \(K\) and an even integer \(m\geq2\), put
\begin{equation}\label{eq:numerator-definition}
 P_{K,m}(T)=(1+T-u_K)^{\delta_m(K)}\LL_K(\theta_K^m,T).
\end{equation}
Lemma~\ref{lem:denominator} and Theorem~\ref{thm:comparison} give
\(P_{K,m}\in\Z_p[[T]]\smallsetminus\{0\}\), with invariants
\(\mu_m(K)\) and \(\lambda_m(K)\).

\begin{lemma}\label{lem:examples-exact-product}
One has
\[
 \ord_p(|K_{2m-2}\OO_{K_n}(p)|)
 =\sum_{\zeta^{p^n}=1}\ord_p(P_{K,m}(u_K^{1-m}\zeta-1)),
 \qquad n\geq0.
\]
\end{lemma}

\begin{proof}
Set \(b=u_K^{1-m}\) and \(f(T)=\LL_K(\theta_K^m,T)\). For
\(\zeta^{p^n}=1\), the definition of \(P_{K,m}\) in \eqref{eq:numerator-definition} gives
\[
 P_{K,m}(b\zeta-1)=(b\zeta-u_K)^{\delta_m(K)}f(b\zeta-1).
\]
The factors \(f(b\zeta-1)\) are defined and nonzero by
Proposition~\ref{prop:finite-product}. The product formula gives
\[\prod_{\zeta^{p^n}=1}(b\zeta-u_K)
 =b^{p^n}-u_K^{p^n}=u_K^{p^n}(u_K^{-mp^n}-1).\]
Taking \(p\)-valuations we get
\[\sum_{\zeta^{p^n}=1}\ord_p(b\zeta-u_K)
 =\ord_p(u_K^{-mp^n}-1)=a_K+n+\ord_p(m).\]
Equations~\eqref{eq:valuation-sum} and \eqref{eq:finite-arithmetic} then give the desired formula. 
\end{proof}

\begin{corollary}\label{cor:examples-exact-linear}
If \(P_{K,m}(T)=TU_K(T)\) for some \(U_K(T)\in\Z_p[[T]]^\times\), then, for every \(n\geq0\),
\[
\begin{gathered}
\ord_p(|K_{2m-2}\OO_{K_n}(p)|)=a_K+n+\ord_p(m-1).
\end{gathered}
\]
In particular, \(\mu_m(K)=0\) and \(\lambda_m(K)=1\). 
\end{corollary}

\begin{proof}
Set \(b=u_K^{1-m}\). For \(\zeta^{p^n}=1\), since \(\ord_p(b\zeta-1)>0\), clearly
\[
  \ord_p(U_K(b\zeta-1))=0.
\]
By Lemma~\ref{lem:examples-exact-product},
\begin{align*}
 \ord_p\bigl(|K_{2m-2}\OO_{K_n}(p)|\bigr)
 &=\sum_{\zeta^{p^n}=1}\ord_p(b\zeta-1)=\ord_p(b^{p^n}-1)
\end{align*}
which is exactly \(a_K+n+\ord_p(m-1)\). 
\end{proof}

Another easy case is the following:
\begin{corollary}\label{cor:ddd}
If \(P_{K,m}(T)\in\Z_p[[T]]^\times\), then for every \(n\geq0\),
\[
  \ord_p(|K_{2m-2}\OO_{K_n}(p)|)=0.
\]
In particular, \(\mu_m(K)=0\) and \(\lambda_m(K)=0\). 
\end{corollary}

\medskip

\subsection{Equal initial groups in two cyclic quintic fields}
\label{subsec:examples-quintic}

Now take \(p=5\). For \(q=11,101\), let \(E_q\) be the unique
degree-\(5\) subfield of \(\Q(\zeta_q)\). Both fields are totally real. 

\begin{proposition}\label{prop:examples-quintic-initial}
One has
\[
 K_2(\OO_{E_{11}})[5^\infty]
 \simeq K_2(\OO_{E_{101}})[5^\infty]
 \simeq\Z/5\Z,
\]
whereas \(\lambda_2(E_{11})=4\),  \(\mu_2(E_{11})=0\) and
\(\lambda_2(E_{101})=20\), \(\mu_2(E_{101})=0\).
\end{proposition}

\begin{proof}
Take \(u_{\Q}=6\) and \(S=S_5(\Q)=\{5\}\). We have
\[
 d_{\Q}=\deg(\Q(\mu_5)/\Q)=4,\qquad \delta_2(\Q)=0.
\]
Use \(s=-1\) and \(\chi=\theta_{\Q}^2\) in
\eqref{eq:specialization} and \(r=2\)
in \eqref{eq:interpolation}, we get
\begin{align*}
 P_{\Q,2}(-5/6)
 &=\widetilde L_{\Q}(\theta_{\Q}^2,6^{-1}-1)
   =L^*_{\Q,S}(\theta_{\Q}^2,-1)=\zeta^{(S)}_{\Q}(-1)=\frac13\in\Z_5^\times.
\end{align*}
Note that \(P_{\Q,2}(0)\equiv P_{\Q,2}(-5/6)\pmod5\) is a unit, Corollary~\ref{cor:ddd} gives
\[
\mu_2(\Q)=\lambda_2(\Q)=0.
\]

The extension \(E_q/\Q\) is cyclic of degree five and ramifies
exactly at \(q\). Since \(\Q_{cyc}/\Q\) is unramified away from
5, \(E_q\) cannot lie in \(\Q_{cyc}\). Hence
\[
 E_q\cap\Q_{cyc}=\Q,\quad R(E_q/\Q)=\{q\},\quad
 s(E_q/\Q)=g_{\Q}(q).
\]
As \(q\equiv1\pmod 5\), 
\[
 t_{\Q}(\sigma_q)=\frac{\log(q)}{\log(6)}.
\]
Lemma~\ref{lem:splitting} and the valuation of the \(5\)-adic logarithm
on \(1+5\Z_5\) give
\begin{align*}
 s(E_q/\Q)&=5^{\ord_5(t_{\Q}(\sigma_q))}=5^{\ord_5(q-1)-1}.
\end{align*}
Apply Theorem~\ref{thm:main} to \(m=2\) we obtain \(\mu_2(E_q)=0\) and 
\begin{align*}
 \lambda_2(E_q)
 =5\lambda_2(\Q)+4\bigl(s(E_q/\Q)-\delta_2(\Q)\bigr)
   =4\cdot5^{\ord_5(q-1)-1}.
\end{align*}
In particular,
\[
 \lambda_2(E_{11})=4,\quad \lambda_2(E_{101})=20.
\]

The remaining assertions follows from Theorem \ref{thm:Wiles}, as well as
\[w_2(E_{11})=264 \qquad \zeta_{E_{11}}(-1)=-\frac{20}{33}\]
and
\[w_2(E_{101})=24 \qquad \zeta_{E_{101}}(-1)=-\frac{1087420}{3}.\]
Here  \(w_2(L)\) for a number field \(L\) is defined in \cite[VI, Definition~2.1]{Wei}. 
\end{proof}

\medskip

\subsection{Exact groups in a quadratic and a non-abelian sextic tower}
\label{subsec:examples-sextic}

We use the notation of
Section~\ref{subsec:cohomology}. Recall that for any field \(K\) with \(\operatorname{char}K \ne p\), we have 
\begin{equation}\label{eq:examples-tate-invariants}
H^0_{\et}\bigl(K,(\Q_p/\Z_p)(j)\bigr)
\simeq
\begin{aligned}
&\{a\in\Q_p/\Z_p: \bigl(\N_K(g)^j-1\bigr)a=0, \forall\ g\in G_K\}.
\end{aligned}
\end{equation}
We also recall the two theorems needed below, where \(^\vee\) indicates the Pontryagin dual.

\begin{existencetheorem}[Local Tate duality {\cite{KM}}]
Let \(p\) be an odd prime, let \(m\geq2\), and let \(k\) be a
finite extension of \(\Q_p\). There is a canonical isomorphism
\begin{equation}\label{eq:examples-local-duality}
 H^2_{\et}(k,\Z_p(m))
 \simeq H^0_{\et}(k,(\Q_p/\Z_p)(1-m))^\vee.
\end{equation}
Both groups are finite cyclic.
\end{existencetheorem}

\begin{existencetheorem}[Poitou--Tate sequence {\cite{KM}}]
Let \(L\) be a number field, let \(p\) be an odd prime, and let
\(m\geq2\). Put \(X_L=\Spec\OO_L[1/p]\). There is an exact
sequence
\begin{equation}\label{eq:examples-duality}
\begin{aligned}
 H^2_{\et}(X_L,\Z_p(m))
 &\xrightarrow{\operatorname{loc}_p}
 \bigoplus_{v\mid p}H^2_{\et}(L_v,\Z_p(m))\\
 &\longrightarrow H^0_{\et}(L,(\Q_p/\Z_p)(1-m))^\vee
 \longrightarrow0,
\end{aligned}
\end{equation}
where \(\operatorname{loc}_p\) is the localization map and the
sum runs over the finite places above \(p\).
\end{existencetheorem}

For the last example take \(p=3\), put \(F=\Q(\sqrt6)\),
and let \(E\) be the splitting field over \(\Q\) of
\[
 f(Y)=Y^3-27Y+18.
\]
The field \(E\) is totally real with
\(\Gal(E/\Q)\simeq S_3\). Its quadratic subfield is \(F\),
and \(E/F\) is cyclic of degree \(3\) with
\(E\cap F_{cyc}=F\). 

\begin{theorem}\label{thm:examples-exact-towers}
For every even \(m\geq2\) and every
\(n\geq0\),
\[
 K_{2m-2}\OO_{F_n}(3)\simeq K_{2m-2}\OO_{E_n}(3)
 \simeq\Z/3^{\,n+1+\ord_3(m-1)}\Z.
\]
In particular, for \(K=F,E\), we have 
\[
 \mu_m(K)=0,\qquad\lambda_m(K)=1.
\]
\end{theorem}

\begin{proof}
Put \(B_n=n+1+\ord_3(m-1)\). The only quadratic subfield of
\(\Q(\mu_{3^\infty})\) is \(\Q(\sqrt{-3})\). Since \(F=\Q(\sqrt6)\), we have
\[
 F\cap\Q(\mu_{3^\infty})=\Q,\qquad a_F=1,\quad d_F=2,
\]
We can choose the generator with \(u_F=4\). As \(m\) is even and \(\theta_F\) is quadratic,
\begin{gather*}
 \theta_F^m=1,\qquad \delta_m(F)=1.
\end{gather*}
Set
\[P_F(T)=P_{F,m}(T)=(T-3)\LL_F(1,T)\in\Z_3[[T]].\]
The prime \(3\) ramifies in \(F\), so there is a unique place \(v\mid3\) of \(F\). Notice that \(F_v=\Q_3(\mu_3)\). 

Put \(S=S_3(F)\). By \eqref{eq:specialization} at \(s=0\) and
\eqref{eq:interpolation} with \(\chi=1\), \(r=1\),
\begin{align*}
 P_F(0)&=-3\widetilde L_{F,S}(1,0)=-3L^{(S)}_F(\theta_F,0).
\end{align*}
For \(g\in G_F\), one has
\(\theta_F(g)=1\) if and only if \(g(\zeta_3)=\zeta_3\).
Since \(\zeta_3\in F_v\), \(\theta_F\) is trivial on the decomposition group at \(v\). Thus
\begin{align*}
 L^{(S)}_F(\theta_F,s)&=(1-3^{-s})L_F(\theta_F,s).
\end{align*}
so that \(P_F(0)=0\). We may write \(P_F(T)=TU_F(T)\) for some \(U_F(T)\in\Z_3[[T]]\). 

Set \(x=-3/4=4^{-1}-1\). By \eqref{eq:specialization} at \(s=-1\)
and \eqref{eq:interpolation} with \(\chi=1\), \(r=2\),
\[P_F(x)=(x-3)\widetilde L_F(1,x)=(x-3)\zeta^{(S)}_F(-1)=\frac{15}{4}\]
In particular, 
\[U_F(-3/4)=-5\equiv U_F(0)\pmod3\]
which implies \(U_F(T)\in\Z_3[[T]]^\times\). By Corollary~\ref{cor:examples-exact-linear},
\begin{equation}\label{eq:examples-linear-numerator}
 |K_{2m-2}\OO_{F_n}(3)|=3^{B_n},\qquad \mu_m(F)=0,\quad\lambda_m(F)=1.
\end{equation}

The splitting field \(E\) is unramified outside the primes dividing \(6\).
The unique place of \(F\) above \(2\) has residue cardinality \(2\),
and \(2\not\equiv1\pmod3\). By Lemma~\ref{lem:ramification-congruence},
that place is unramified in \(E/F\). Thus
\[
 R(E/F)=\varnothing,\qquad s(E/F)=0.
\]
The compositum \(F_{cyc}=F\Q_{cyc}\) is abelian over \(\Q\).
Since \(E/\Q\) is non-abelian and \(\deg(E/F)=3\), we see that
\[E\cap F_{cyc}=F, \quad E\cap\Q_{cyc}=\Q, \quad E_n=E\Q_n=EF_n.\]
These particularly give \(a_E=a_F=1\) and \(\deg(E_n/F_n)=3\). We choose \(u_E=u_F=4\). By
Theorem~\ref{thm:main} and \eqref{eq:examples-linear-numerator},
\begin{equation}\label{eq:examples-sextic-invariants}
 \mu_m(E)=0,\qquad
 \lambda_m(E)=3\cdot1+2(0-1)=1.
\end{equation}
The field \(E\) is totally real, so \(d_E=2\), \(\delta_m(E)=1\),
and \(\theta_E^m=1\). Thus
\[
 P_E(T)=P_{E,m}(T)=(T-3)\LL_E(1,T)\in\Z_3[[T]].
\]
For each \(w\mid3\), we have \(F_v=\Q_3(\mu_3)\subset E_w\), so that 
\(\theta_E\) is trivial on the decomposition group at \(w\). Similarly to the case of \(F\), one can deduce that
\[P_E(0)=-3\LL_E(1,0)=0.\]
\eqref{eq:examples-sextic-invariants} then gives
\begin{gather*}
 P_E(T)=TU_E(T),\qquad U_E(T)\in\Z_3[[T]]^\times.
\end{gather*}
By Corollary~\ref{cor:examples-exact-linear},
\begin{equation}\label{eq:examples-sextic-numerator}
 |K_{2m-2}\OO_{E_n}(3)|=3^{B_n}.
\end{equation}

By Theorem~\ref{thm:QL}, for any number field \(L\),
\[
 K_{2m-2}\OO_L(3)\simeq H^2_{\et}(X_L,\Z_3(m)),\qquad
 X_L=\Spec\OO_L[1/3].
\]
For \(L=F_n,E_n\), let \(c\in G_L\) be complex conjugation. Since
\(L\) is totally real and \(1-m\) is odd, we have \(\N_L(c)=-1\) and
\[\N_L(c)^{1-m}-1=-2\in\Z_3^\times.\]
Take \(g=c\) in \eqref{eq:examples-tate-invariants} we obtain
\[H^0_{\et}(L,(\Q_3/\Z_3)(1-m))=0.\]
As a result, \eqref{eq:examples-duality} gives the surjection
\begin{equation}\label{eq:examples-localization-surjective}
 K_{2m-2}\OO_L(3)\twoheadrightarrow
 \bigoplus_{w\mid3}H^2_{\et}(L_w,\Z_3(m)).
\end{equation}

The field \(\Q_n\) has a unique place over \(3\). Its completion is
the degree-\(3^n\) subfield of \(\Q_3(\mu_{3^{n+1}})\), and
\(F_v\) is the
degree-two subfield. Because the degrees are coprime, their compositum
is exactly \(\Q_3(\mu_{3^{n+1}})\).
Hence \(F_n\) has a unique place \(v_n\mid3\) and
\[(F_n)_{v_n}=\Q_3(\mu_{3^{n+1}}),\qquad
 \im\N_{(F_n)_{v_n}}=1+3^{n+1}\Z_3.\]
It is easy to calculate that
\[\ord_3\bigl((1+3^{n+1})^{1-m}-1\bigr)=n+1+\ord_3(m-1)=B_n.\]
Thus the invariance condition in \eqref{eq:examples-tate-invariants} is equivalent to
\(a\in3^{-B_n}\Z_3/\Z_3\), and \eqref{eq:examples-local-duality} gives
\begin{align*}
 H^2_{\et}((F_n)_{v_n},\Z_3(m))
 \simeq\Z/3^{B_n}\Z.
\end{align*}
By \eqref{eq:examples-linear-numerator}, the two groups in
\eqref{eq:examples-localization-surjective} for \(L=F_n\) have
the same order. Hence this surjection is an isomorphism and
\[
 K_{2m-2}\OO_{F_n}(3)\simeq\Z/3^{B_n}\Z.
\]

For every \(w\mid3\) in \(E_n\), the inclusion
\((F_n)_{v_n}\subset(E_n)_w\) induces the injection
\begin{equation}\label{eq:examples-local-inclusion}
 H^0_{\et}((F_n)_{v_n},(\Q_3/\Z_3)(1-m))
 \lhook\joinrel\longrightarrow
 H^0_{\et}((E_n)_w,(\Q_3/\Z_3)(1-m)).
\end{equation}
Thus each local \(H^0_{\et}\) group on the right has order at least
\(3^{B_n}\). By \eqref{eq:examples-local-duality}, the same lower
bound holds for each local \(H^2_{\et}\) group. Let \(r_n\) be the
number of places of \(E_n\) above \(3\). By
\eqref{eq:examples-sextic-numerator} and the surjection
\eqref{eq:examples-localization-surjective},
\[
 3^{r_nB_n}\leq \prod_{w\mid3}|H^2_{\et}((E_n)_w,\Z_3(m))|
 \leq |K_{2m-2}\OO_{E_n}(3)|=3^{B_n}.
\]
Since \(r_n\geq1\) and \(B_n>0\), there is exactly one place
\(w_n\mid3\).
Both \eqref{eq:examples-local-inclusion} and
\eqref{eq:examples-localization-surjective} for \(L=E_n\) are
therefore isomorphisms. Local Tate duality then gives
\begin{align*}
 K_{2m-2}\OO_{E_n}(3)&\simeq H^2_{\et}((E_n)_{w_n},\Z_3(m))
 \simeq \Z/3^{B_n}\Z.
\end{align*}
This proves the theorem. 
\end{proof}

\end{document}